%% file: CentralElements.tex
\documentclass[10pt, reqno, a4wide]{amsart}
\usepackage{amsthm,amsmath,amssymb, amsrefs}
\usepackage{ifthen}
\usepackage{hyperref}
\usepackage[all, cmtip]{xy}
\usepackage{pdfpages}
\usepackage{graphics}
\usepackage{mathrsfs}
\usepackage{enumitem}
\usepackage{mathtools}
\usepackage[noabbrev]{cleveref}

\input{math}

\makeatletter
\newcommand{\stmtlabel}{\expanded{\noexpand\label[\@currenvir]}}
\makeatother
\newcommand{\stmtrefname}[3]{%
  \Crefname{#1}{#2}{#3}%
  \Crefformat{#1}{#2~##2##1##3}}
\stmtrefname{thm}{Theorem}{Theorems}
\stmtrefname{intthm}{Theorem}{Theorems}
\stmtrefname{prop}{Proposition}{Propositions}
\stmtrefname{coro}{Corollary}{Corollaries}
\stmtrefname{lemm}{Lemma}{Lemmas}
\stmtrefname{setup}{Setup}{Setups}
\stmtrefname{fact}{Fact}{Facts}
\stmtrefname{conj}{Conjecture}{Conjectures}
\stmtrefname{intconj}{Conjecture}{Conjectures}

\newcommand{\Id}{\mathrm{Id}}
\newcommand{\Lie}{\mathrm{Lie}}

\newcommand{\der}{\mathrm{der}}
\newcommand{\Zar}{\mathrm{Zar}}
\newcommand{\res}{\mathrm{res}}
\newcommand{\sep}{\mathrm{sep}}
\newcommand{\geo}{\mathrm{geo}}

\newcommand{\tor}{\mathrm{tor}}
\newcommand{\Fr}{\mathrm{Fr}}
\newcommand{\Frob}{\mathrm{Frob}}
\newcommand{\Pow}{\mathrm{Pow}}
\newcommand{\pr}{\mathrm{pr}}
\newcommand{\oxi}{\overline{\xi}}
\newcommand{\orho}{\overline{\rho}}
\begin{document}

\title{On certain central elements in the monodromy of compatible systems in positive characteristic}
%\begin{center} {\bf Draft - not for distribution}\end{center}

\author{F\'elix Baril Boudreau}
\address{Departamento de Matem\'aticas\\
CUNEF Universidad, Madrid, Espa\~na}
\email{felix.baril@cunef.edu}

\author{Sebastian Petersen}
\address{Fachbereich Mathematik und Naturwissenschaften\\
Universität Kassel, Kassel, Germany}
\email{petersen@mathematik.uni-kassel.de}


\maketitle

\begin{abstract}  Let $X$ be a smooth geometrically connected variety over a finite field of characteristic $p$. 
We consider a semisimple $\Qq$-rational compatible system $(\rho_\ell: \pi_1(X)\to \GL_n(\Qq_\ell))_{\ell\neq p}$ of representations, pure of non-zero weight. We prove the existence of a family $(z_\ell)_{\ell\gg 0}$ such that each $z_\ell$ lies in the center of 
$\rho_\ell(\pi_1(X))$ and with some control over the eigenvalues of the $z_\ell$: There exists a finite  $\Gal(\Qq)$-stable set $W$ of $p$-Weil numbers of non-zero weight such that 
for all $\ell\gg 0$ all eigenvalues of $z_\ell$ lie in $W$. Moreover all $w\in W$ have the same weight. 
We apply this to prove a vanishing theorem in Galois cohomology. 
Furthermore we use the construction to make progress on  the Geyer-Jarden conjecture about torsion of abelian varieties over finitely generated fields of positive characteristic.
\end{abstract}

%\tableofcontents
\section{Introduction}
For a field $K$ of characteristic $p\ge 0$, we denote by $\ol{K}$ an algebraic closure of $K$, by $K^\sep$ the separable closure of $K$ in $\ol{K}$ and  let $\Gal(K)=\Gal(K^\sep/K)$ be the \textit{absolute}
\textit{Galois group} of $K$. We denote by $\Nn^*=\{1,2,3,\cdots\}$ the set of all positive integers and by $\Ll$ the set of all prime numbers. Let $\Ll'=\Ll\setminus \{p\}$. For an Abelian variety $A/K$, we denote 
for $\ell\in\Ll'$ by 
$$T_\ell(A)=\plim_{m\in\Nn^*} A(K^\sep)[\ell^{m}]$$
its \textit{Tate module}. It is a free $\Zz_\ell$-module of rank $2\dim(A)$. We put $V_\ell(A):=T_\ell(A)\otimes_{\Zz_\ell}\Qq_\ell$. Let $G_{A, \ell}\subset \GL_{T_\ell(A)}(\Zz_\ell)$ be the image of the $\ell$-adic representation of $\Gal(K)$ on $T_\ell(A)$. 
For every $n\in\Nn^*$ coprime to $p$, let 
$\oG_{A, n}$ be the image of the mod-$n$ representation of $\Gal(K)$ on $A[n](K^\sep)$.  We identify $A[\ell](K^\sep)$ with $T_\ell(A)\otimes_{\Zz_\ell}\Ff_\ell$.

The following theorem of Bogomolov and Serre offers important information about the centers of the monodromy groups $G_{A,\ell}$. 

\begin{thm}[Bogomolov \cite{Bogomolov1} \cite{Bogomolov2}, Serre \cite{Serre-Bayer}] Let $A$ be an Abelian variety over a number field $K$ with $\dim(A)>0$. 
Then $G_{A,\ell}$ contains an open subgroup of the group of homotheties $\Zz_\ell^\times \Id_{T_\ell(A)}$, and the function
$$\Ll\to \Nn^*, \ \ell \mapsto [\Zz_\ell^\times \Id_{T_\ell(A)}: G_{A, \ell} \cap \Zz_\ell^\times \Id_{T_\ell(A)}]$$ is bounded. 
\end{thm} 

Many theorems about Abelian varieties over number fields depend crucially on this theorem.
For example, the theorem of Bogomolov and Serre plays an important role in proving vanishing theorems in the Galois cohomology of Abelian varieties.
Such vanishing theorems are important in the Kummer theory of Abelian varieties \cite{1979-Ribet}, \cite{1988-Hindry}, in Larsen's work on the support problem \cite[p. 401]{larsen-support} and in his work on the structure of Mordell-Weil groups over fields generated by torsion points of Abelian varieties \cite{2005-Larsen}. Here is a theorem of that flavour.

\begin{thm}[{Larsen \cite[p. 401]{larsen-support}, \cite[Thm. 2.4]{2005-Larsen}}] \stmtlabel{int:larsen} Let $A$ be an Abelian variety over a number field $K$. For all but finitely many $\ell\in\Ll$ and all $j\in\Nn$, we have
$H^j(G_{A, \ell}, T_\ell(A))=0$ and $H^j(\oG_{A, \ell}, A(\oK)[\ell])=0$. 
\end{thm}

The theorem of Bogomolov and Serre also plays a key role in the contribution \cite{JJ} of Jacobson and Jarden to the Geyer--Jarden conjecture
(see \cite{GJ-ELL} and \Cref{Geyer_Jarden_Conjecture} below).
 
For a profinite group $\Gamma$, let $\mu_\Gamma$ be the unique Haar measure on $\Gamma$ in the sense of \cite[18.4]{FJ}. It is complete and normalized so that $\mu_\Gamma(\Gamma)=1$.

\begin{thm}[{Jacobson-Jarden \cite[Theorem 2.7. (a) and Theorem 3.7 (b)]{JJ}}]\stmtlabel{jac-jarden}
Let $K$ be a finitely generated field of characteristic $p\ge 0$. Let $e\in\Nn^*$. For every $\sigma:=(\sigma_1,\cdots, \sigma_e)$ in $\Gal(K)^e$, let $\ol{K}(\sigma)$ be the subfield of $\ol{K}$ fixed by $\sigma_1,\cdots, \sigma_e$.
There is a subset $M(e)$ of $\Gal(K)^e$ of measure $0$ such that for every $\sigma\in\Gal(K)^e\setminus M(e)$ and every Abelian variety $B/\ol{K}(\sigma)$, the following is true.
\begin{enumerate}[label=(\alph*)]
\item The $\ell$-primary torsion subgroup $B(\ol{K}(\sigma))[\ell^\infty]$ is finite for all $\ell\in\Ll$. 
\item If $p=0$ and $e\ge 2$, then there are only finitely many $\ell\in\Ll$ such that $B(\ol{K}(\sigma))[\ell]\neq 0$.
\end{enumerate}
\end{thm}

For part (a) of \Cref{jac-jarden}, Jacobson and Jarden give two proofs:
one using homotheties in characteristic zero and the other valid in every
characteristic and independent of homotheties.
Here Part (b) of \Cref{jac-jarden} crucially depends on the theorem of Bogomolov and Serre which enters in the proof of  \cite[Theorem 3.7, p.~27]{JJ}. 

The theorem of Bogomolov and Serre has also numerous other applications, and we do not try to be exhaustive here.

If one wants to prove an analogue of part (b) of \Cref{jac-jarden} or of \Cref{int:larsen} over a finitely generated field $K$ of characteristic $p>0$, then 
one immediately faces the following problem: There is no direct analogue of the Bogomolov-Serre theorem over such fields! 
Zarhin (see \cite{2007-Zarhin}) pointed out that for every ordinary elliptic curve $A/\Ff_q$, the group $G_{A,\ell}\cap \Zz_\ell^\times \Id_{T_\ell(A)}$ is finite for every $\ell\in\Ll\setminus \{p\}$. Furthermore, Zarhin has shown in his paper ``Abelian varieties without homotheties'' \cite[Theorem 1.4 and Example 4.3]{2007-Zarhin} that the same can happen for non-isotrivial Abelian varieties over a global function field. 

To address this general problem, for $\dim(A)>0$ we will construct for all but finitely many $\ell\in\Ll\setminus \{p\}$ a non-trivial element $z_\ell$ in the center of $G_{A, \ell}$ along with suitable information about the eigenvalues of $z_\ell$. We use these central elements instead of homotheties to prove positive characteristic analogues of 
\Cref{jac-jarden} (b) and \Cref{int:larsen}. With a view to further applications, we construct these central elements not only for Abelian varieties but rather in the context of certain compatible systems of Galois representations in positive characteristic. 

\subsection{A construction of good central elements}\label{sec12}
Let $X$ be a smooth geometrically connected variety over a finite field $\Ff_q$ of characteristic $p$, with étale fundamental group $\pi_1(X)$ (we omit the base point). Let $\Ll':=\Ll\setminus\{p\}$. Let $w\in \Zz\setminus\{0\}$. Let
                 $(\rho_\ell: \pi_1(X)\to \GL_{V_\ell}(\Qq_\ell))_{\ell\in \Ll\setminus \{p\}}$ be a semisimple $\Qq$-rational compatible system of representations on finite-dimensional $\Qq_\ell$-vector spaces $V_\ell$
                 pure of weight $w$.  
                 Throughout, index sets $L$ of primes are understood to be non-empty.
For  $L\subset \Ll\setminus \{p\}$, let $\rho_L: \pi_1(X)\to \prod_{\ell\in L}\GL_{V_\ell}(\Qq_\ell)$ be the homomorphism induced by the $\rho_\ell$ for $\ell\in L$. 
                 Let $$\Pi=\pi_1(X),\ G_\ell=\rho_\ell(\Pi)\ \mbox{and}\ G_L=\rho_L(\Pi)$$ for $\ell\in \Ll\setminus \{p\}$ and $L\subset  \Ll\setminus \{p\}$. Suppose the dimension $n$ of this compatible system is positive. 
                 
                 For $\ell\in \Ll$, we fix an embedding 
                 $\iota_\ell: \ol{\Qq}\to \ol{\Qq}_\ell$. Let $\ol{\Zz}$ be the integral closure of $\Zz$ in $\ol{\Qq}$. 
                 
                 \begin{intdefi} Let $W$ be a $\Gal(\Qq)$-stable subset of the group $\ol{\Zz}[p^{-1}]^\times$ of units of the localization $\ol{\Zz}[p^{-1}]$. Let $\ell\in\Ll'$ and $L\subset \Ll'$. An element $z_\ell\in \GL_{V_\ell}(\Qq_\ell)$ is said to be \textit{$W$-controlled} if
every zero $b\in \ol{\Qq}_\ell$ of the characteristic polynomial  $$\det(\Id_{V_\ell}T-z_\ell|V_\ell)$$ satisfies $b\in \iota_\ell(W)$. An element $z_L=(z_\ell)_{\ell\in L}\in \prod_{\ell\in L}  \GL_{V_\ell}(\Qq_\ell)$ 
is said to be \textit{$W$-controlled} if $z_\ell$ is $W$-controlled for every $\ell\in L$. 
\end{intdefi}

                 \begin{intthm}[\Cref{thm:central1}]\stmtlabel{thm:intro-central}  
                 There exists  $v\in\Nn^*$, a finite $\Gal(\Qq)$-stable set $W\subset \ol{\Zz}[p^{-1}]^\times$ of $q$-Weil numbers of weight $vw$, a subset $L$ of $\Ll'$ and an element 
                 $z_L=(z_\ell)_{\ell\in L}$ in the center of $G_L$ such that $\Ll'\setminus L$ is finite and such that $z_L$ is $W$-controlled. 
		\end{intthm} 
		
		The elements $z_\ell$ need not be homotheties. Note, however, that by Schur's Lemma, for each $\ell\in L$, the element $z_\ell$ acts on every irreducible constituent of 	
		$V_\ell\otimes_{\Qq_\ell} \ol{\Qq}_\ell$ as a scalar. The $W$-controlledness can be viewed as a kind of weak $\ell$-independence for the eigenvalues of the $z_\ell$. 
		The fact that $W$ consists of $q$-Weil numbers of non-zero weight implies a \emph{non-triviality condition} for the $z_\ell$. 
				
For every $\ell\in L$, let $T_\ell$ be a $\Pi$-invariant lattice in $V_\ell$ and let $\oz_\ell$ be the image of $z_\ell$ in $\GL_{T_\ell}(\Ff_\ell)$ under the canonical reduction map $\GL_{T_\ell}(\Zz_\ell)\to\GL_{T_\ell}(\Ff_\ell)$.
\begin{intcoro}[\Cref{non-trivial1}] There are only finitely many $\ell\in L$ for which $1$ is an eigenvalue of $\oz_\ell$.
		\end{intcoro}
		
		\subsection{A vanishing result in Galois cohomology}
		We keep the notation from \Cref{sec12}. For each $\ell\in\Ll'$, choose a $\Pi$-invariant lattice $T_\ell\subset V_\ell$, put $\oT_\ell=T_\ell/\ell T_\ell$ and let $\oG_\ell$ be the image of $G_\ell$ in $\GL_{\oT_\ell}(\Ff_\ell)$.  We obtain the following Galois cohomology vanishing results by combining \Cref{thm:intro-central} with Sah's Lemma. 
		\begin{intthm}[\Cref{vanish}] There is a cofinite subset $L$ of $\Ll'$ such that the following hold.
		\begin{enumerate}[label=(\alph*)]
		\item For every $\ell\in L$ and every $j\in\Nn$, we have $H^j(G_\ell, T_\ell)=0$.
		\item For every $\ell\in L$ and every $j\in\Nn$, we have $H^j(G_\ell, \oT_\ell)=0$.
		\item For every $\ell\in L$ and every $j\in\Nn$, we have $H^j(\oG_\ell, \oT_\ell)=0$.
		\end{enumerate} 
		\end{intthm}
		
		\subsection{Application to the conjecture of Geyer and Jarden}
		Let $K$ be a finitely generated field of characteristic $p>0$. 
		Every $\eta\in \Gal(K)$ extends uniquely to an automorphism of the algebraic closure $\ol{K}$ of $K^\sep$ denoted again by $\eta$. For every $e\in\Nn^*$, every extension $N$ of $K$ contained in 		$\ol{K}$ and every 
		$\sigma:=(\sigma_1,\cdots, \sigma_e)$ in $\Gal(K)^e$, let $N(\sigma)$ be the fixed field in $N$ of $\sigma_1,\cdots, \sigma_e$. In particular, $\ol{K}(\sigma)$ is the 
		maximal purely inseparable extension of $K^\sep(\sigma)$.  We use the measure on $\Gal(K)^e$ specified before \Cref{jac-jarden}.
		
		In 1978, Geyer and Jarden stated the following conjecture and solved it for elliptic curves. 
		
		\begin{conj}[Geyer--Jarden \cite{GJ-ELL}]\stmtlabel{Geyer_Jarden_Conjecture} Let $K$ be a finitely generated field of characteristic $p\ge 0$. Let $e\in\Nn^*$. 
		There exists a subset $M(e)$ of $\Gal(K)^e$ of measure $0$, depending on $e$, such that for every $\sigma\in\Gal(K)^e\setminus M(e)$ and every Abelian variety $B/\ol{K}(\sigma)$ of dimension
		$\dim(B)\ge 1$, the following holds true. 
			\begin{enumerate}
				\item[(a)] If $e= 1$, then there are infinitely many $\ell\in \Ll$ with $B(\ol{K}(\sigma))[\ell]\neq 0$. 
				\item[(b)] If $e\ge 2$, then there are only finitely many  $\ell\in \Ll$ with $B(\ol{K}(\sigma))[\ell]\neq 0$. 
				%\item[(c)] If $e\ge 1$, then the $\ell$-primary part $B(\ol{K}(\sigma))[\ell^\infty]$ is finite for all $\ell\in \Ll$. 
			\end{enumerate}
		\end{conj}

		A result of Jacobson and Jarden (see \cite[Main Theorem (a)]{JJ} and \Cref{jac-jarden} (a)) was formerly Part (c) of the conjecture. Part (a) was proved by Zywina \cite{zywina} 		over number fields  building on work \cite{gj-torsion} of Geyer and Jarden.  Jarden and the second author \cite{jp-gj} generalized to a proof of Part (a) 
		over finitely generated fields of characteristic zero.
		In \cite{2013-Arias-de-Reyna_Gajda_Petersen}*{Theorem 4.1, Theorem 7.1} 
		Arias-de-Reyna, Gajda and the second author have shown that for a polarized Abelian variety $A/K$ with big monodromy 
		the conclusions of
		Parts (a) and  (b) hold true outside a subset of $\Gal(K)^e$ of measure zero. For $p>0$ and $e\ge 3$, the authors of this text recently proved in \cite[Theorem~G]{2026-Baril_Boudreau_Petersen} the conclusion of part (b) of the conjecture  outside a subset of $\Gal(K)^e$ of measure zero for each abelian variety $A/K$ satisfying the homothety condition (H) from \cite{2026-Baril_Boudreau_Petersen}. In the recent preprint 
		\cite{hui-zhou}, Hui and Zhou
		prove that for an non-CM Abelian variety $A/K$ with connected algebraic monodromy groups the conclusion of
		Part (a) holds true  outside a subset of $\Gal(K)$ of measure zero in case $p>0$. Moreover, in case $p>0$ for every abelian variety over $K$ there exists a finite extension $K'$ of $K$ such that
		the conclusion of
		Part (a) holds true for all $\sigma\in \Gal(K')$   outside a subset of $\Gal(K')$ of measure zero by \cite[Theorem 1.6]{hui-zhou}. 
		
		We prove Part (b) of the conjecture in case $p>0$ for $e\ge 3$ and combine that result with \cite[Main Theorem (a)]{JJ} to deduce by \cite[Lemma 3.6]{JJ} the following 
		
		\begin{intthm}[\Cref{gj-main-thm}] Let $K$ be a finitely generated field of characteristic $p> 0$. Let $e\ge 3$. 
		There exists a subset $M(e)$ of $\Gal(K)^e$ of measure $0$ such that for every $\sigma\in\Gal(K)^e\setminus M(e)$ and every Abelian variety $B/\ol{K}(\sigma)$, 
		the torsion subgroup $B(\ol{K}(\sigma))_\tor$ of $B(\ol{K}(\sigma))$ is finite.
		\end{intthm} 
		
		%The case $e=2$ is more difficult and will be addressed as part of ongoing work. 
		 After we had completed and circulated this preprint, Xuyang Chen announced on December 1, 2026 \cite{2026-Chen}  a proof of the full Geyer–Jarden
conjecture on arXiv.

\subsection*{Acknowledgements}
The project started when F.B.B. was a
postdoctoral fellow at the Universit\'e du Luxembourg. This research was
funded in part by the Luxembourg National Research Fund (FNR), grant
reference 501100001866-17921905. 
For the purpose of open access, and in
fulfilment of the obligations arising from the grant agreement, the
authors have applied a Creative Commons Attribution 4.0 International
(CC BY 4.0) licence to any Author Accepted Manuscript version arising
from this submission. While F.B.B. was a CRM postdoctoral fellow at Concordia University 
from April to August 2026, he received funding from the NSERC grant DG-155635-2019 of Chantal David.
The project was continued and completed when
F.B.B. was Assistant Professor at CUNEF Universidad.  S.P. acknowledges a visit at Adam Mickiewickz University Pozna\'n in autumn 2026, where part of this work was done. 
We both thank Anna Codoret for a mail \cite{2026-Cadoret} from August 2026  establishing \Cref{anna}. Without her generous help this work would not have been possible. 
We are grateful to Dan Haran for his insightful correspondence on the cohomology of profinite groups. Finally we thank Chun-Yin Hui for his interest in our work.

\section{Notation and preliminaries}\stmtlabel{notation} 

Let $\Ll$ be the set of prime numbers, $\Nn^*$ the set of positive integers and $\Nn$ the set of non-negative integers.
For every $m\in\Nn^*$, we
define $[m]=\{1,\cdots, m\}$. A subset $N$ of a set $M$ is said to be \emph{cofinite} in $M$ if its complement $M\setminus N$ is finite.

For a field $K$, fix an algebraic closure $\oK$, let $K^\sep$ be the separable closure of $K$ in $\ol{K}$ and let $\Gal(K)$ be its absolute Galois group.
We let $\ol{\Zz}$ (respectively, $\ol{\Zz}_\ell$) be the integral closure of $\Zz$ (respectively, of $\Zz_\ell$) in $\ol{\Qq}$ (respectively, $\ol{\Qq}_\ell$). We fix once and for all for every $\ell\in\Ll$ an embedding $\iota_\ell: \ol{\Qq}\to \ol{\Qq}_\ell$. Let $\kappa_\ell$ be the residue field of $\ol{\Zz}_\ell$; it is an algebraic closure of $\Ff_\ell$. 
When $p$ is a prime and $\ell\in\Ll\setminus \{p\}$, we consider the composite homomorphism
$$\res_\ell: \ol{\Zz}[p^{-1}]\to \ol{\Zz}_\ell\to \kappa_\ell$$
where the left hand side is the restriction of $\iota_\ell$ to $\ol{\Zz}[p^{-1}]$ and the right hand side the reduction modulo the unique maximal ideal of $\ol{\Zz}_\ell$. For $a\in \ol{\Zz}[p^{-1}]^\times$ and $\ell\in\Ll'$, let $\ord_\ell(a):=\ord_{\kappa_\ell^\times}(\res_\ell(a))$.

A \textit{$K$-variety} is a separated scheme of finite type over $K$. For a scheme $X$ and $x\in X$, we denote by $k(x)$ its \textit{residue field} and by $|X|$ the set of all closed points of $X$. A \textit{geometric point} $\ox$ of $X$ is a morphism 
$\Spec(\Omega)\to X$, where $\Omega$ is a separably closed field.
Let $\ox$ be a geometric point of $X$, localized at $x\in X$. Then $\pi_1(X, \ox)$ denotes the \textit{\'etale fundamental group} of $X$ in the sense of \cite[Exp.~V, \S7]{SGA1}. An \textit{\'etale cover} of $X$ is an $X$-scheme $X'$ that is finite and \'etale over $X$. 

Let $q$ be a positive integral power of a prime $p$ and $w\in\Rr$. An element $a\in \ol{\Qq}$ is said to be a \textit{$q$-Weil number of weight $w$} if $|i(a)|=q^{w/2}$ for 
every field embedding $i: \ol{\Qq}\to \Cc$, where $|-|$ is the usual complex absolute value. We let $\widehat{\Ww}_q(w)$ be the set of all $q$-Weil numbers of weight $w$. We furthermore define
$\Ww_q(w)\mathrel{:=}\widehat{\Ww}_q(w)\cap \ol{\Zz}[p^{-1}]^\times$, $\Ww_q^+\mathrel{:=}\bigcup_{w>0} \Ww_q(w)$ and $\Ww_q^-\mathrel{:=}\bigcup_{w<0} \Ww_q(w)$.

Now let $X$ be a smooth and geometrically connected variety over $\Ff_q$, let $x\in |X|$, and let $\Ll'=\Ll\setminus \{p\}$. Choose a geometric point $\ox$ localized at $x$. Let $\xi$ be the generic point of $X$ and $\oxi$ a geometric generic point of $X$. The choice of an \'etale path $\gamma$ from $\ox$ to $\oxi$ determines an isomorphism $\pi_1(X, \ox)\to \pi_1(X, \oxi)$. Moreover, there is a natural homomorphism $\pi_1(x, \ox)\to \pi_1(X, \ox)$ induced by $\Spec(k(x))\to X$, and $\pi_1(x, \ox)$ is isomorphic to $\Gal(k(x))$. The profinite group $\pi_1(x, \ox)$ is topologically generated by the geometric 
Frobenius element. We denote by $\Frob_x$ the image of that geometric Frobenius element under the composite homomorphism
$$\pi_1(x,\ox)\to \pi_1(X,\ox)\to \pi_1(X, \oxi).$$ Recall that $\Frob _x$ depends on the choice of $\ol{x}$ and $\gamma$ only up to conjugation in $\pi_1(X,\oxi)$ (see \cite[Tag~0BND]{stacks-project}).

For every $\ell\in\Ll'$, let 
$V_\ell$ be a finite-dimensional $\Qq_\ell$-vector space and $\rho_\ell: \pi_1(X, \oxi)\to \GL_{V_\ell}(\Qq_\ell)$ a continuous homomorphism.
The family of homomorphisms $\rho_\bullet:=(\rho_\ell)_{\ell\in\Ll'}$ is said to be a \textit{compatible system} if there exists for every $x\in |X|$ a polynomial $P_x(T)\in \Qq[T]$ such that 
$\det(\Id_{V_\ell} T- \rho_\ell(\Frob_x)|V_\ell)=P_x(T)$ 
for all $\ell\in\Ll'$. Let $w\in\Rr$. 
Such a compatible system $\rho_\bullet$ is said to be \emph{semisimple} if for every $\ell\in\Ll'$, the representation $\rho_\ell$ is semisimple. 
Such a compatible system $\rho_\bullet$ is said to be \emph{pure of weight $w$} if for every $x\in |X|$, every root $a\in \ol{\Qq}$ of $P_x(T)$ 
is a $(\#k(x))$-Weil number of weight $w$. If  $\rho_\bullet$ is a compatible system, then $\dim(V_\ell)=\deg(P_x(T))$ for all $\ell\in \Ll'$ and all $x\in |X|$. Hence there exists 
a unique $n\in\Nn$ such that $n=\dim(V_\ell)$ for all $\ell\in\Ll'$ and $n$ is said to be the \emph{dimension} of $\rho_\bullet$.  

For every $\ell\in \Ll'$, let $\VVV_\ell$ be a $\Qq_\ell$-local system on $X$. For every geometric point $\ox$ of $X$, the stalk $\VVV_{\ell, \ox}$ is a continuous $\Qq_\ell$-representation of $\pi_1(X, \ox)$. Let $\rho_\ell: \pi_1(X, \oxi)\to \GL_{V_\ell}(\Qq_\ell)$ be the homomorphism describing the action on $V_\ell:=\VVV_{\ell, \oxi}$. 
We call $(\VVV_\ell)_{\ell\in\Ll'}$ a \emph{compatible family} of $\Qq_\ell$-local systems on $X$ if $(\rho_\ell)_{\ell\in\Ll'}$ is a compatible system in the sense above. 
A compatible  family of $\Qq_\ell$-local systems  $(\VVV_\ell)_{\ell\in\Ll'}$ is said to be \emph{semisimple} (respectively, \emph{pure of weight $w$}) if $(\rho_\ell)_{\ell\in\Ll'}$  is semisimple 
(respectively, pure of weight $w$). 

Reductive and semisimple group schemes over $\Zz_\ell$ are assumed to be connected, that is, both their special and generic fibres are connected. If $\GGG$ is a reductive 
$\Zz_\ell$-group scheme, then we denote by $\GGG^\der$ its \textit{derived group scheme}. 

For a profinite group $\Gamma$, a topological $\Gamma$-module $M$
and $j\in\Nn$, we write $H^j(\Gamma,M)$ for the $j$-th cohomology group
of the complex of continuous inhomogeneous cochains of $\Gamma$ with
coefficients in $M$.

%For a profinite group $\Gamma$ we denote by $\mu_\Gamma$ the unique Haar measure on $\Gamma$, normalized so that $\mu_\Gamma(\Gamma)=1$. 

\section{Construction of certain central elements}
\begin{setup}\stmtlabel{setup:compsys}
We keep the notation of the previous section.
Let $X$ be a smooth geometrically connected variety over $\Ff_q$. %The smoothness hypothesis on $X$ enters through \Cref{anna}. 
Let $\Ll'=\Ll\setminus \{p\}$. 
Let $\oxi$ be a geometric generic point of $X_{\ol{\Ff}_q}$. Let $w\in \Zz\setminus \{0\}$. 
%$(\VVV_\ell)_{\ell\in\Ll'}$ be a semisimple compatible family of $\Qq_\ell$-local systems on $X$, pure of %(non-zero!) 
%weight $w$.  Let $V_\ell:=\VVV_{\ell, \oxi}$ and  
For $\ell\in\Ll'$, let $V_\ell$ be a finite-dimensional $\Qq_\ell$-vector space and $(\rho_\ell: \pi_1(X, \oxi)\to \GL_{V_\ell}(\Qq_\ell))_{\ell\in\Ll'}$ 
a semisimple compatible system of representations of $\pi_1(X,\oxi)$ pure of weight $w$. For every subset $L$ of $\Ll'$, we denote by 
$\rho_L: \pi_1(X, \oxi)\to \prod_{\ell\in L} \GL_{V_\ell}(\Qq_\ell)$ the homomorphism induced by the $\rho_\ell$ for $\ell\in L$. 

For every $\ell\in\Ll'$, we choose a $\pi_1(X, \oxi)$-stable lattice $T_\ell$ in $V_\ell$. 

We let $n$ be the dimension of that compatible system and assume throughout that $n>0$. We put 
\begin{align*}
&\Pi\mathrel{:=}\pi_1(X, \oxi) &&\Pi^{\geo}\mathrel{:=}\pi_1(X_{\ol{\Ff}_q}, \oxi)\\
&G_\ell:=\rho_\ell(\Pi) && G_\ell^\geo\mathrel{:=}\rho_\ell(\Pi^\geo)\\
&G_L\mathrel{:=}\rho_L(\Pi) && G_L^\geo\mathrel{:=}\rho_L(\Pi^\geo)\\
&\Fr_{x, \ell}\mathrel{:=}\rho_\ell(\Frob_x) \\
&\Fr_{x, L}\mathrel{:=}\rho_L(\Frob_x) \\
\end{align*}
for $\ell\in\Ll'$,  $L\subset \Ll'$ and $x\in |X|$. 
\end{setup}

For every closed subgroup $H$ of $\GL_{T_\ell}(\Zz_\ell)$, let $H^\Zar$ be the \textit{Zariski closure} of $H$ in $\GL_{T_\ell}$. Note that $H^\Zar$ is a group scheme over $\Zz_\ell$. 

\begin{fact}[\cite{2026-Cadoret}, \cite{cht}] \stmtlabel{anna} There is an integer $c(n)\ge 1$ depending only on the dimension $n$ of the compatible system, a connected \'etale cover $X^\dagger$ of $X$, a geometric point $\oxi^\dagger$ of $X^\dagger_{\ol{\Ff}_q}$ over $\oxi$, and a finite subset $\Lambda$ of $\Ll'$ 
such that, if we put 
\begin{align*}
&\Pi^\dagger\mathrel{:=}\pi_1(X^\dagger, \oxi^\dagger) &&\Pi^{\dagger, \geo}\mathrel{:=}\pi_1(X^\dagger, \oxi^\dagger)\cap \Pi^\geo\\
&G_\ell^\dagger\mathrel{:=}\rho_\ell(\Pi^\dagger) && G_\ell^{\dagger, \geo}\mathrel{:=}\rho_\ell(\Pi^{\dagger, \geo})\\
&\GGG_\ell\mathrel{:=}(G_\ell^\dagger)^\Zar && \GGG_\ell^\geo\mathrel{:=}(G_\ell^{\dagger, \geo})^\Zar
\end{align*}
for $\ell\in \Ll'$, the following holds true for all  $\ell\in \Ll'\setminus \Lambda$. 
\begin{enumerate}[label=(\alph*)]
\item The $\Zz_\ell$-group scheme $\GGG_\ell^\geo$ is semisimple. 
\item The $\Zz_\ell$-group scheme $\GGG_\ell$ is reductive and its derived group scheme is $\GGG_\ell^\geo$. 
\item The profinite group $G_\ell^{\dagger, \geo}$ is topologically generated by the $\ell$-Sylow subgroups of $\GGG_\ell^\geo(\Zz_\ell)$ and 
$[\GGG_\ell^\geo(\Zz_\ell):\rho_\ell(\Pi^{\dagger, \geo})  ]\le c(n)$. 
\end{enumerate}
\end{fact}

%\begin{rema} There exists a connected \'etale cover $X^{\dagger\dagger}$ of $X^\dagger$ which is a connected \'etale Galois cover of $X$. 
%Replacing $X^\dagger$ by $X^{\dagger\dagger}$ does neither change $\GGG_\ell$ nor $\GGG_\ell^\geo$ for $\ell\in\Ll'\setminus \Lambda$. Moreover this replacement does not change $G_\ell^{\dagger, \geo}$ as long as $\ell\in \Ll'$ is coprime to the degree $\delta$ of $X^{\dagger\dagger}$ over $X$ because for $\ell\in \Ll'$ coprime to $\delta$ the $\ell$-Sylow-subgroups of $G_\ell^\dagger$ lie in $\rho_\ell(\pi_1(X^{\dagger\dagger}))$. 

%We replace $X^\dagger$ by $X^{\dagger\dagger}$ and $\Lambda$ by
%$\Lambda\cup \{\ell\in \Ll': \mbox{$\ell$ divides $\delta$}\}$. After that replacement $X^\dagger$ is a Galois cover of $X$, $\Pi^\dagger$ a normal subgroup of $\Pi$ and the conclusions of \Cref{anna} still hold true. 
%\end{rema}

Let $d$ be the degree of the connected \'etale cover $X^\dagger/X$. We define
\begin{align*}
&G_L^\dagger\mathrel{:=}\rho_L(\Pi^\dagger) && G_L^{\dagger, \geo}\mathrel{:=}\rho_L(\Pi^{\dagger, \geo}).
\end{align*}

\begin{rema} In the proof of \Cref{thm:intro-central},  we cannot avoid keeping track of the finite \'etale cover $X^\dagger$. In fact, we shall first construct a central element $z_L^\dagger$
of $G_L^\dagger$ having the desired properties. Passage to a central element of $G_L$ itself is then possible but non-trivial. 
\end{rema}

For the rest of this section, we fix a point $x\in |X|$.

\begin{lemm}  \stmtlabel{decompose-frob} Let $u:=d!\cdot (2^n)!\cdot c(n)!$ and $L:=\Ll'\setminus (\Lambda\cup \{2,3\})$. 
There exists
an element $z_L^\dagger\mathrel{:=}(z_\ell^\dagger)_{\ell\in L}$ in the center of $G_L^\dagger$ and 
an element $g_L^\dagger\mathrel{:=}(g_\ell^\dagger)_{\ell\in L}\in G_L^{\dagger, \geo}$ such that $\Fr_{x, L}^u=z_L^\dagger g_L^\dagger$. 
\end{lemm}

\begin{proof} 
 Let $\ell \in L$. We have $[\Pi:\Pi^\dagger]=d$ and $\Frob_x\in \Pi$. Hence $\Frob_x^{d!}\in \Pi^\dagger$. 
It follows that $\Fr_{x, \ell}^{d!}\in G_\ell^\dagger$. 

Let $\ZZZ_\ell$ be the center of the reductive $\Zz_\ell$-group scheme 
$\GGG_\ell$ (see \Cref{anna}) and recall that $\GGG_\ell^\geo=\GGG_\ell^\der$. There is a canonical fpqc-epimorphism
$$m: \ZZZ_\ell\times \GGG_\ell^\geo\to \GGG_\ell, (x,y)\mapsto xy$$
and its kernel $\KKK$ is the center of the semisimple $\Zz_\ell$-group scheme $\GGG_\ell^\geo$. This kernel is finite over $\Zz_\ell$. Now $2^n$ is an upper bound for the orders of the centers of the semisimple subgroup schemes of $\GL_{n, \Qq_\ell}$ \cite[Lemma 3.6]{bgp}. Hence the order of the finite group
$\KKK(\ol{\Qq}_\ell)$ divides $(2^n)!$. Taking $\Gal(\Qq_\ell)$-invariants of the central extension 
$$1\to  \KKK(\ol{\Qq}_\ell)\to  \ZZZ_\ell(\ol{\Qq}_\ell) \times \GGG_\ell^\geo(\ol{\Qq}_\ell)\to \GGG_\ell(\ol{\Qq}_\ell)\to 1$$ 
 gives the exact sequence
\begin{equation}\label{eq:central-boundary}
 \ZZZ_\ell({\Qq}_\ell) \times \GGG_\ell^\geo({\Qq_\ell})\buildrel m \over \longrightarrow\GGG_\ell({\Qq}_\ell)\buildrel \partial\over \longrightarrow H^1(\Gal(\Qq_\ell),  \KKK(\ol{\Qq}_\ell)).
\end{equation}
Note that $H^1(\Gal(\Qq_\ell),  \KKK(\ol{\Qq}_\ell))$ is a group (rather than a pointed set) because $\KKK(\ol{\Qq}_\ell)$ is abelian and $\partial$ is a homomorphism (rather than a map of pointed sets) because the kernel of $m$ is central. 
The cohomology group $H^1(\Gal(\Qq_\ell),\KKK(\ol{\Qq}_\ell))$ is annihilated by $(2^n)!$. 
Recall that $\Fr_{x, \ell}^{d!}\in G_\ell^\dagger\subset \GGG_\ell(\Zz_\ell)$. It follows that the cohomology class $\partial( \Fr_{x, \ell}^{d!(2^n)!})$ vanishes. 
Let $Y$ be the scheme-theoretic fibre of $m$ over the $\Zz_\ell$-point $\Fr_{x,\ell}^{d!(2^n)!}: \Spec(\Zz_\ell)\to \GGG_\ell$ of $\GGG_\ell$. Then there exists $(\tilde{z}_\ell, \tilde{g}_\ell)\in Y(\Qq_\ell)$. 
Now $Y$ is a $\KKK$-torsor over $\Spec(\Zz_\ell)$, hence finite (and thus proper) over $\Zz_\ell$. Hence $Y(\Qq_\ell)=Y(\Zz_\ell)$. It follows that 
$(\tilde{z}_\ell, \tilde{g}_\ell)\in  \ZZZ_\ell({\Zz}_\ell) \times \GGG_\ell^\geo({\Zz_\ell})$. Furthermore,  $\Fr_{x, \ell}^{d!(2^n)!} = \tilde{z}_\ell \tilde{g}_\ell$ and thus
$$\Fr_{x, \ell}^u=\Fr_{x, \ell}^{d!(2^n)!(c(n)!)} = (\tilde{z}_\ell \tilde{g}_\ell)^{c(n)!}= \tilde{z}_\ell^{c(n)!} \tilde{g}_\ell^{c(n)!}.$$
As $\tilde{g}_\ell\in \GGG_\ell^\geo(\Zz_\ell)$, we see by Part (c) of \Cref{anna} that 
 $g_\ell^\dagger:=\tilde{g}_\ell^{c(n)!}$ lies in $G_\ell^{\dagger, \geo}$. The element $z_\ell^\dagger:= \tilde{z}_\ell^{c(n)!}$ satisfies
 $ z_\ell^\dagger= \Fr_{x, \ell}^u (g_\ell^\dagger)^{-1}$ and thus lies in $G_\ell^\dagger$. Moreover, $z_\ell^\dagger\in \ZZZ_\ell(\Qq_\ell)$. This implies that 
 $z_\ell^\dagger$ lies in the center of $G_\ell^\dagger$. Moreover, $\Fr_{x, \ell}^u= z_\ell^\dagger g_\ell^\dagger$.
 
 Consider the elements $z_L^\dagger=(z_\ell^\dagger)_{\ell\in L}$ and $g_L^\dagger=(g_\ell^\dagger)_{\ell\in L}$ of $\prod_{\ell\in L} \GGG_\ell(\Qq_\ell)$. We have 
 $\Fr_{x, L}^u= z_L^\dagger g_L^\dagger$. It remains to show that $z_L^\dagger\in Z(G_L^\dagger)$ and $g_L^\dagger\in G_L^{\dagger, \geo}$. 

 We let $\mathrm{Lie}(\ell)$ be the class of all finite simple Lie groups in characteristic $\ell$ and $\Sigma_\ell=\mathrm{Lie}(\ell)\cup \{\Zz/\ell\Zz\}$. The reduction map $\GGG_\ell^\geo(\Zz_\ell)\to \GGG_\ell^\geo(\Ff_\ell)$ is surjective by smoothness of the semisimple group scheme $\GGG_\ell^\geo$ and has pro-$\ell$ kernel. Applying Serre's description of the composition factors of $\GGG_\ell^\geo(\Ff_\ell)$ in
 \cite[Lemma 1]{serre-ind}, we see that every finite simple quotient of every open normal subgroup of $\GGG_\ell^\geo(\Zz_\ell)$ lies in $\Sigma_\ell$ or is cyclic of order prime to $\ell$.  
 By \Cref{anna} (c), the group $G_\ell^{\dagger, \geo}$ is topologically generated by the $\ell$-Sylow subgroups of $\GGG_\ell^\geo(\Zz_\ell)$ for $\ell\in L$. In particular, it is normal in
 $\GGG_\ell^\geo(\Zz_\ell)$ and its finite simple quotients all have orders divisible by $\ell$. Thus every finite simple quotient of $G_\ell^{\dagger, \geo}$ lies in $\Sigma_\ell$. 
 Recall that $2,3\notin L$. By \cite[Théorème 5]{serre-ind}, where Serre credits Artin \cite{1955-Artin} and Kimmerle--Lyons--Sandling--Teague \cite{1990-KLST}, we have $\Sigma_{\ell_1}\cap \Sigma_{\ell_2}=\emptyset$ for all $\ell_1, \ell_2 \in L$ with
 $\ell_1\neq \ell_2$. Thus the groups 
 $G_{\ell_1}^{\dagger, \geo}$ and $G_{\ell_2}^{\dagger, \geo}$ do not have a finite simple quotient in common for $\ell_1, \ell_2 \in L$ with
 $\ell_1\neq \ell_2$. By \cite[Lemme 2]{serre-ind}, it follows that 
 $$G_L^{\dagger, \geo}=\prod_{\ell\in L} G_\ell^{\dagger, \geo}.$$
 We know that $g_\ell^\dagger\in G_\ell^{\dagger, \geo}$ for every $\ell\in L$. It follows that $g_L^\dagger\in G_L^{\dagger, \geo}$. Moreover, 
 $\Fr_{x, L}^u= z_L^\dagger g_L^\dagger$ and $\Fr_{x, L}^u\in G_L^\dagger$. This shows that $z_L^\dagger=\Fr_{x, L}^u (g_L^\dagger)^{-1} \in G_L^\dagger$. 
 Furthermore, we know that $z_\ell^\dagger\in Z(G_\ell^\dagger)$ for $\ell\in L$. 
 Thus $z_L^\dagger$ commutes coordinate wise with every element of $G_L^\dagger$. It follows that  $z_L^\dagger\in Z(G_L^\dagger)$. 
\end{proof}
\begin{rema}
One could also work in the proof of  \Cref{decompose-frob} with non-abelian fpqc cohomology in the sense of Giraud \cite[Chap.~III]{1971-Giraud}.
\end{rema}

We next have to establish information about the eigenvalues of the central elements $z_\ell^\dagger$. 
There exists a polynomial $P_x(T)\in \Qq[T]$ such that $$\det(\Id_{V_\ell} T- \Fr_{x, \ell}|V_\ell)=P_x(T)$$
for all $\ell\in\Ll'$ and such that there exist $(\#k(x))$-Weil numbers $a_1, \cdots, a_n\in\ol{\Qq}$ of weight $w$ with $P_x(T)=\prod_{j=1}^n (T-a_j)$. For every $\ell\in \Ll'$ 
and $j\in [n]$, we have
$\iota_\ell(a_j)\in \ol{\Zz}_\ell^\times$ because $\Fr_{x, \ell}\in \GL_{T_\ell}(\Zz_\ell)$ and $\iota_\ell(a_j)$ is an eigenvalue of $\Fr_{x,\ell}$. Since $P_x(T)\in\Qq[T]$, every conjugate of $a_j$ is also a root of $P_x(T)$. Thus $a_j$ is a unit at every place away from $p$, and hence 
$a_j\in \ol{\Zz}[p^{-1}]^\times$. 

This gives the following remark.

\begin{rema} Each $a_j$ lies in $\Ww_q(w[k(x):\Ff_q])$.  
\end{rema}

\begin{lemm} \stmtlabel{lemm:ev1} Let $L$, $u$ and $z_L^\dagger$ be as in \Cref{decompose-frob}. 
Let $u'=[k(x):\Ff_q]u$. There exists a finite $\Gal(\Qq)$-stable subset $W_0$ of $\Ww_q(u' w)$ such that $z_L^\dagger$ is $W_0$-controlled.
\end{lemm}

\begin{proof} For a subset $M$ of $\ol{\Qq}^\times$, let 
$$\Pow_n(M)\mathrel{:=}\{b\in \ol{\Qq}^\times|\exists r, s\in [n]\;\exists (c_1,\cdots,c_s)\in M^s: b^r=c_1\cdots c_s\}$$
and $W_0=\Pow_n(\{a_1^u,\cdots, a_n^u\}) \cap \Ww_q(u' w)$. This is a finite $\Gal(\Qq)$-stable subset of $\Ww_q(u' w)$. 

Let $\ell\in L$. Let $b\in \ol{\Qq}_\ell$ be a root of $Q_\ell^\dagger(T):=\det(T\Id_{V_\ell}-z_\ell^\dagger|V_\ell)$. 
Write $\ol{V}_\ell=V_\ell\otimes_{\Qq_\ell} \ol{\Qq}_\ell$. The Zariski closure of $G_\ell^\dagger$ in $\GL_{\ol{V}_\ell}$ is $\ol{\GGG}_\ell:=\GGG_\ell\otimes_{\Zz_\ell} \Spec(\ol{\Qq}_\ell)$
and $\ol{\GGG}_\ell$ is a reductive $\ol{\Qq}_\ell$-group. Hence the representation of $\ol{\GGG}_\ell$ on $\ol{V}_\ell$ is semisimple. A $\ol{\Qq}_\ell$-subspace of $\ol{V}_\ell$ is 
 $\ol{\GGG}_\ell$-invariant if and only if it is $G_\ell^\dagger$-invariant because $G_\ell^\dagger$ is Zariski dense in $\ol{\GGG}_\ell$. Hence $\ol{V}_\ell$ is a semisimple 
 $\ol{\Qq}_\ell$-representation of $G_\ell^\dagger$. Write it
as a direct sum 
$$\ol{V}_\ell=V_{\ell}^{(1)}\oplus\cdots \oplus V_{\ell}^{(n_\ell)}$$
of simple $\ol{\Qq}_\ell$-representations of $\Pi^\dagger$. 
Consider the representation $r_\ell^{(j)}: \ol{\GGG}_\ell\to \GL_{V_\ell^{(j)}}$ of $\ol{\GGG}_\ell$ on $V_\ell^{(j)}$.
Let $z_\ell^{(j)}$ (respectively, $G_\ell^{(j)}$) be the image of $z_\ell^\dagger$ (respectively, $G_\ell^\dagger$) in
$\GL_{V_\ell^{(j)}}$. Let $Q_\ell^{(j)}(T)\mathrel{:=}\det(T\Id_{V_\ell^{(j)}}-z_\ell^{(j)})$ be the characteristic polynomial of $z_\ell^{(j)}$ acting on $V_\ell^{(j)}$. Then
$Q_\ell^\dagger(T)= Q_\ell^{(1)}(T)\cdots Q_\ell^{(n_\ell)}(T)$. Thus there exists $j\in [n_\ell]$ such that $Q_\ell^{(j)}(b)=0$. 
The map $$h:  V_\ell^{(j)}\to V_\ell^{(j)},\ h(x)=z_\ell^{(j)} x-bx$$
is an endomorphism of the $\Pi^\dagger$-module $V_\ell^{(j)}$ because $z_\ell^{(j)}$ lies in the center of $G_\ell^{(j)}$. Moreover, $\det(h)=0$. It follows that 
$\ker(h)\neq \{0\}$. As $V_\ell^{(j)}$ is simple, $\ker(h)=V_\ell^{(j)}$ and $h=0$. Thus $z_\ell^{(j)} x=bx$, that is, $z_\ell^{(j)}$ acts by a homothety on
$V_\ell^{(j)}$. Let $t=\dim(V_\ell^{(j)})$. Let $\det_\ell^{(j)}: \GL_{V_\ell^{(j)}}\to \Gg_m$ be the determinant and 
let $\chi_\ell=\det_\ell^{(j)}\circ r_\ell^{(j)}$ be the resulting character of $\ol{\GGG}_\ell$. It follows that 
\begin{align}\label{eq:chi}
\chi_\ell(z_\ell^\dagger)=\det\nolimits_\ell^{(j)}(z_\ell^{(j)})=
\det\nolimits_\ell^{(j)} (b \Id_{V_\ell^{(j)}})=b^t.
\end{align}
On the one hand, $\chi_\ell$ is trivial on $\GGG_{\ell, \ol{\Qq}_\ell}^\geo$ because $\GGG_{\ell, \ol{\Qq}_\ell}^\geo$ is a semisimple $\ol{\Qq}_\ell$-group. We have
$\Fr_{x, \ell}^u=z_\ell^\dagger g_\ell^\dagger$ with an element $g_\ell^\dagger\in \GGG_\ell^\geo(\Qq_\ell)$. Thus 
\begin{align}\label{eq:chi2}
\chi_\ell(\Fr_{x,\ell}^u)=\chi_\ell(z_\ell^\dagger g_\ell^\dagger)=\chi_\ell(z_\ell^\dagger)\chi_\ell(g_\ell^\dagger)=\chi_\ell(z_\ell^\dagger)\buildrel
\text{\eqref{eq:chi}}\over = b^t.
\end{align}
On the other hand, let $F_\ell^{(j)}\mathrel{:=} r_\ell^{(j)}(\Fr_{x, \ell}^u)$ and $P_\ell^{(j)}(T)$ be the characteristic polynomial of $F_\ell^{(j)}$ acting on $V_{\ell}^{(j)}$. Then 
$$\prod_{j=1}^n (T-\iota_\ell(a_j^u))= \det(T\Id_{V_\ell}- \Fr_{x, \ell}^u) =P_\ell^{(1)}(T)\cdots P_\ell^{(n_\ell)}(T)$$ and thus there exist $j_1,\cdots, j_t\in [n]$ such that 
$P_\ell^{(j)}(T)=\prod_{i=1}^t (T-\iota_\ell(a_{j_i}^u))$. It follows that 
$\chi_\ell(\Fr_{x,\ell}^u)=\det_\ell^{(j)}( F_\ell^{(j)})=\iota_\ell(a_{j_1}^u \cdots a_{j_t}^u)$ and hence 
 \begin{align}\label{eq:chi3}
b^t \buildrel
\text{\eqref{eq:chi2}}\over = \chi_\ell(\Fr_{x,\ell}^u)= \iota_\ell(a_{j_1}^u \cdots a_{j_t}^u).
\end{align}
Since $\iota_\ell(\ol{\Qq})$ is algebraically closed, $b=\iota_\ell(\beta)$ for some $\beta\in\ol{\Qq}$ satisfying
$\beta^t=\prod_{i=1}^t a_{j_i}^u$. Thus $\beta\in\Pow_n(\{a_1^u,\cdots,a_n^u\})$. 
For every embedding $\sigma:\ol{\Qq}\to\Cc$, we have
\begin{align}\label{eq:eqnabtst}
|\sigma(\beta)|^t=\prod_{i=1}^t|\sigma(a_{j_i})|^u=(\#k(x))^{uwt/2}
\end{align} 
where $|\sigma(\beta)|$ and $\#k(x)$ are positive real numbers. 
Taking the positive real $t$-th root in Equation \eqref{eq:eqnabtst} gives $|\sigma(\beta)|=q^{u'w/2}$. Since $\beta^t=\prod_{i=1}^t a_{j_i}^u$ is a unit at every place away from $p$, so is $\beta$. Hence $\beta\in\Ww_q(u'w)$, and so $\beta\in W_0$ as desired. 
\end{proof}

%\begin{lemm} There exists a positive integer $v$, a finite $\Gal(\Qq)$-stable subset $W$ of $\Ww_q(v w)$ and an element $z_L=(z_\ell)_{\ell\in L}$ in the center of $G_L$ with the following properties. For every $\ell\in L$ and every root $b\in \ol{\Qq}_\ell$ of the polynomial $$Q_\ell(T):=\det(T\Id_{V_\ell}-z_\ell|V_\ell)$$ 
%we have $b\in \iota_\ell(W)$. 
%\end{lemm}

\begin{thm}\stmtlabel{thm:central1}
There exists a cofinite subset $L$ of $\Ll'$, an element $v$ of $\Nn^*$, a finite $\Gal(\Qq)$-stable subset $W$ of $\Ww_q(vw)$ and an element $z_L=(z_\ell)_{\ell\in L}$ in the center of 
$G_L$ such that $z_L$ is $W$-controlled. 
\end{thm}

\begin{proof} We let $\Pi^{\dagger\dagger}\mathrel{:=}\bigcap_{h\in \Pi} h \Pi^\dagger h^{-1}$ and $G_L^{\dagger\dagger}\mathrel{:=}\rho_L(\Pi^{\dagger\dagger})$. Then $\Pi^{\dagger\dagger}$ is an 
open normal subgroup of $\Pi$ contained in $\Pi^\dagger$ and $[\Pi:\Pi^{\dagger\dagger}]$ divides 
$d!$. It follows that $\delta:=[G_L: G_L^{\dagger \dagger}]$ divides $d!$. Let $z_L^{\dagger\dagger}:=(z_L^\dagger)^\delta$ and note that
\begin{align}\label{eq:dagdagcenter}
z_L^{\dagger\dagger}=(z_\ell^{\dagger\dagger})_{\ell\in L}\in G_L^{\dagger\dagger}\cap Z(G_L^\dagger)\subset Z(G_L^{\dagger\dagger}).
\end{align}
Let  $u'\in\Nn^*$  and $W_0$ be the subset of $\Ww_q(u'w)$ from \Cref{lemm:ev1}. Then for each 
$\ell\in L$ and each eigenvalue $b\in \ol{\Qq}_\ell$ of $z_\ell^{\dagger\dagger}$ there exists $\beta\in W_0$ with $b=\iota_\ell(\beta^\delta)$ (*).

We choose representatives $g_1, \cdots, g_\delta\in G_L$ for $G_L/G_L^{\dagger\dagger}$ and define 
\begin{align}\label{eq:hjprod}
z_L:=\prod_{j=1}^\delta \underbrace{g_j  z_L^{\dagger\dagger}  g_j^{-1}}_{=:h_j}.
\end{align}

We have $z_L^{\dagger\dagger} \in Z(G_L^{\dagger\dagger})$ by \Cref{eq:dagdagcenter}, the group $Z(G_L^{\dagger\dagger})$ is a characteristic subgroup of $G_L^{\dagger\dagger}$ and 
 $G_L^{\dagger\dagger}$ is normal in $G_L$. Thus $Z(G_L^{\dagger\dagger})$ is normal in $G_L$, and then $h_j\in  Z(G_L^{\dagger\dagger})$ for each $j\in [\delta]$. 
It follows that 
\begin{align}\label{eq:hjcommute}
h_ih_j=h_j h_i\ \forall i,j\in [\delta].
\end{align}   

Let $f\in G_L$. There exists a permutation $\sigma$ of $[\delta]$ and for every $j$ an $f'_j\in G_L^{\dagger\dagger}$ such that $fg_j=g_{\sigma(j)} f'_j$ and thus 
$$fz_Lf^{-1}=\prod_{j=1}^\delta g_{\sigma(j)} f'_j z_L^{\dagger\dagger} (f'_j)^{-1} g_{\sigma(j)}^{-1}
\buildrel\text{\eqref{eq:dagdagcenter}}\over  = \prod_{j=1}^\delta g_{\sigma(j)} z_L^{\dagger\dagger}  g_{\sigma(j)}^{-1} \buildrel \text{\eqref{eq:hjcommute}} \over=z_L.$$
Hence $z_L$ lies in the center of $G_L$. 

 Let $\ell\in L$ and $b\in \ol{\Qq}_\ell$ an eigenvalue of $z_\ell$. 
 Let $h_{j,\ell}$ be the $\ell$-component of $h_j$. From \Cref{eq:hjcommute}, we infer that one can trigonalize the $h_{j, \ell}$ simultaneously over $\ol{\Qq}_\ell$.  By \Cref{eq:hjprod}, it follows that there exists for every $j\in [\delta]$
 an eigenvalue $b_j\in \ol{\Qq}_\ell$ of $h_{j, \ell}$ such that $b=b_1\cdots b_\delta$. 
 As $h_{j, \ell}$ is conjugate to $z_\ell^{\dagger\dagger}$ in $\GL_{V_\ell}(\Qq_\ell)$, we see that $b_j$ is an eigenvalue of $z_\ell^{\dagger\dagger}$. Finally, 
  (*) implies that there exists for every $j\in [\delta]$ an element $\beta_j\in W_0$ such that $b_j=\iota_\ell(\beta_j^\delta)$. It follows that 
  $b=\iota_\ell(\prod_{j=1}^{\delta}\beta_j^\delta)$. Thus the conclusion of the Theorem holds with $v=\delta^2 u'$ and the $\Gal(\Qq)$-stable subset 
    $W=\{\prod_{j=1}^\delta \beta_j^\delta: \beta_1,\cdots,\beta_\delta\in W_0\}$ of $\Ww_q(v w)$. 
\end{proof}

\begin{rema} By \cite[Proposition 4.3]{bgp2} there exists a number field $E$ such that (notation as in \cite{bgp2})
$\rho_\bullet\otimes_{\Qq_\ell} E$ splits up as a direct sum of absolutely irreducible $E$-rational compatible systems. 
The proof of \cite[Proposition 4.3]{bgp2} relies on deep automorphic input such as Lafforgue's global  Langlands correspondence. 
Using the information from \cite[Proposition 4.3]{bgp2} it can be shown, that in the situation of \Cref{thm:central1} the element $z_L=(z_\ell)_{\ell\in L}$ can be chosen in such a way that the following additional property holds: There exists a polynomial $H(T)\in \Qq[T]$ such that
$\det(T\Id_{V_\ell}-z_\ell|V_\ell)=H(T)$ for all $\ell\in L$. 
We neglect to prove this refinement of  \Cref{thm:central1}, since  \Cref{thm:central1} suffices for our applications and also because 
we want to avoid to use such deep input. 
\end{rema}

\section{Vanishing results in Galois cohomology}
We consider the situation of \Cref{setup:compsys}. 
For $\ell\in \Ll'$, 
we let $\orho_\ell: \Pi\to \GL_{T_\ell}(\Ff_\ell)$ be the representation of $\Pi$ on $\oT_\ell=T_\ell\otimes_{\Zz_\ell} \Ff_\ell$ 
associated with $\rho_\ell$ and let 
$\oG_\ell=\orho_\ell(\Pi)$.

\begin{lemm} \stmtlabel{non-trivial1} Let $W$ be a finite $\Gal(\Qq)$-stable subset of $\Ww_q^+\cup \Ww_q^-$. Let $L$ be a subset of $\Ll'$ and $g=(g_\ell)_{\ell\in L}\in \prod_{\ell\in L} \GL_{T_\ell}(\Zz_\ell)$ a 
$W$-controlled element. Let $\og_\ell$ be the image of $g_\ell$ in $\GL_{T_\ell}(\Ff_\ell)$. 
Then, for all but finitely many $\ell\in L$, $\og_\ell$ does not have $1$ as an eigenvalue and $\det(\Id-g_\ell)\in\Zz_\ell^\times$. 
\end{lemm}

\begin{proof} For every $a\in W$, the non-zero weight of $a$ implies $a\neq 1$. Hence $1-a$ is a unit at all but finitely many finite places of $\Qq(a)$. As $W$ is finite, there exists a finite subset $\Sigma$ of $L$ such that $1-\iota_\ell(a)\in\ol{\Zz}_\ell^\times$ for all $a\in W$ and all $\ell\in L\setminus\Sigma$.
For every $\ell\in L\setminus\Sigma$, $W$-controlledness gives $a_{1,\ell},\ldots,a_{n,\ell}\in W$ such that
$\det(\Id_{T_\ell}-g_\ell|T_\ell)=\prod_{j=1}^n(1-\iota_\ell(a_{j,\ell}))$.
Thus  $\det(\Id_{T_\ell}-g_\ell|T_\ell)$ belongs to $\Zz_\ell^\times$. Hence $\det(\Id_{T_\ell}-g_\ell|T_\ell)\in\Zz_\ell^\times$ and this implies
$\det(\Id_{\oT_\ell}-\og_\ell|T_\ell)\in\Ff_\ell^\times$.
\end{proof} 

The following fact is known as ``Lemma of Sah'' in the literature. 

\begin{fact}[{\cite[Proposition 2.7]{Sah}, \cite[Prop. 6.7.11(b)]{RZ}, \cite[Lemma A.2]{BR}}] \stmtlabel{sah} Let $\Gamma$ be a profinite group, let $M$ be a
topological $\Gamma$-module and let $z\in Z(\Gamma)$. For every
$j\in\Nn$, the endomorphism $$z-1: M\to M;\ x\mapsto zx-x$$ of $M$ induces the zero endomorphism
of $H^j(\Gamma,M)$. In particular, if $z-\Id_M$ is an
automorphism of the topological module $M$, then $H^j(\Gamma,M)=0$ for every $j\in\Nn$.
\end{fact}

\begin{thm} \stmtlabel{vanish} There exists a cofinite subset $L'$ of $\Ll'$ such that the following holds.
\begin{enumerate}[label=(\alph*)]
\item For every $\ell\in L'$ and every $j\in\Nn$, we have $H^j(G_\ell, T_\ell)=0$.
\item For every $\ell\in L'$ and every $j\in\Nn$, we have $H^j(G_\ell, \oT_\ell)=0$.
\item For every $\ell\in L'$ and every $j\in\Nn$, we have $H^j(\oG_\ell, \oT_\ell)=0$.
\end{enumerate} 
\end{thm}

\begin{proof} By \Cref{thm:central1},
there exists a cofinite subset $L$ of $\Ll'$, an element $v$ of $\Nn^*$, a finite $\Gal(\Qq)$-stable subset $W$ of $\Ww_q(vw)$ and an element $z_L=(z_\ell)_{\ell\in L}$ in the center of $G_L$ such that $z_L$ is $W$-controlled. Then $W\subset \Ww_q^+\cup \Ww_q^-$. \Cref{non-trivial1} ensures that 
$\det(\Id_{T_\ell}-z_\ell|T_\ell)\in \Zz_\ell^\times$ for all but finitely many $\ell\in L$. Hence there exists a cofinite subset $L'$ of $L$, such that 
for every $\ell\in L'$, multiplication by $1-z_\ell$ acts on $T_\ell$ and on $\oT_\ell$ as an automorphism. Since $G_L\to G_\ell$ is surjective, $z_\ell\in Z(G_\ell)$. Parts (a) and (b) are now immediate from \Cref{sah}. The projection $G_\ell\to \oG_\ell$ is surjective. Hence the image
$\oz_\ell$ of $z_\ell$ in $\oG_\ell$ lies in the center of $\oG_\ell$. Furthermore, $1-\oz_\ell$ acts on $\oT_\ell$ as an automorphism. Now \Cref{sah} implies (c). 
\end{proof}

\section{Counting elements that have $1$ as an eigenvalue}
\begin{setup}\stmtlabel{setup:complete}
We consider the situation of \Cref{setup:compsys}. 
For $\ell\in \Ll'$, 
we let $\orho_\ell: \Pi\to \GL_{T_\ell}(\Ff_\ell)$ be the representation of $\Pi$ on $\oT_\ell=T_\ell\otimes_{\Zz_\ell} \Ff_\ell$ 
associated with $\rho_\ell$. 
Let 
\begin{align*}
\oG_\ell&=\orho_\ell(\Pi),\\
\oE_\ell&=\{g\in \oG_\ell: \det(\Id_{\oT_\ell}-g)=0\},\\
E_\ell&=\orho_\ell^{-1}(\oE_\ell)
\end{align*}
\end{setup}

\begin{lemm} \stmtlabel{lemm:jj} Let $n\in\Nn^*$, $\ell\in\Ll$ and let $G$ be a subgroup of $\GL_n(\Ff_\ell)$. Let $E=\{g\in G: \det(\Id-g)=0\}$. Let $z\in Z(G)$. Let $c_1,\cdots, c_n\in \ol{\Ff}_\ell^\times$ 
such that
$\det(\Id T-z|\Ff_\ell^n)=\prod_{j=1}^n (T-c_j)$. Then $$\frac{\#E}{\# G}\le\sum_{j=1}^n \ord_{\ol{\Ff}_\ell^\times}(c_j)^{-1}.$$
\end{lemm}

\begin{proof} Let $C=\langle z \rangle$. It suffices to show that for every coset $Cg$ of $C$ in $G$, we have 
$\#(E\cap Cg)/\#Cg\le\sum_{j=1}^n \ord_{\ol{\Ff}_\ell^\times}(c_j)^{-1}.$
Let $U=\{u\in \{1,\cdots, \#C\}: z^u g\in E\}$. Then $\# U=\#(E\cap Cg)$. Moreover, $\#Cg=\#C$. Hence it is enough to show that
$\#U/\#C\le\sum_{j=1}^n \ord_{\ol{\Ff}_\ell^\times}(c_j)^{-1}.$
Let $b_1,\cdots, b_n\in \ol{\Ff}_\ell$ 
such that
$\det(\Id T-g|\Ff_\ell^n)=\prod_{j=1}^n (T-b_j)$. One can trigonalize $z$ and $g$ simultaneously over $\ol{\Ff}_\ell$. Hence, after reordering the $c_j$, we have
$\det(\Id T-z^u g|\Ff_\ell^n)=\prod_{j=1}^n(T- b_j c_j^u)$ for all $u\in\Zz$. Let $U_j=\{u\in \{1,\cdots, \#C\}: c_j^u=b_j^{-1}\}$. We have $U= \bigcup_{j=1}^n U_j$. Hence it is enough to show that
$\#U_j/\#C\le \ord_{\ol{\Ff}_\ell^\times}(c_j)^{-1}$ for all $j\in [n]$. 
The fibres of the epimorphism
$$\Zz/(\#C)\Zz\to \langle c_j\rangle,\  u\mapsto c_j^u$$
are either empty or 
have cardinality $\#C/\ord_{\ol{\Ff}_\ell^\times}(c_j)$. Hence $\#U_j\le\#C/\ord_{\ol{\Ff}_\ell^\times}(c_j)$, and thus $\#U_j/\#C\le\ord_{\ol{\Ff}_\ell^\times}(c_j)^{-1}$, as desired.
We have shown that 
\begin{align}\label{eq:Eestimate}
\frac{\# E}{\# G}\le\sum_{j=1}^n \ord_{\ol{\Ff}_\ell^\times}(c_j)^{-1}
\end{align}
as desired. 
\end{proof}

\begin{lemm} \stmtlabel{lemm:weilredsum} For every $a\in \Ww_q^+\cup \Ww_q^-$ and every $e\in \Rr$ with $e>2$, we have $\sum_{\ell\in\Ll'} \ord_\ell(a)^{-e}<\infty$. 
\end{lemm}

\begin{proof}
Put $K=\Qq(a)$ and choose a power $D$ of $p$ such that $Da$ is an
algebraic integer. For every integer $r\ge 1$, put
$A_r=|N_{K/\Qq}((Da)^r-D^r)|$. Since $a$ has nonzero weight,
it is not a root of unity. Thus $A_r$ is a positive integer.

Put $C=\prod_{\sigma:K\hookrightarrow\Cc}(|\sigma(Da)|+D)$.
For each $\sigma$, we have
$|\sigma(Da)^r-D^r|\le (|\sigma(Da)|+D)^r$, so $A_r\le C^r$.

If $\ord_\ell(a)=r$, then $\res_\ell(a)^r=1$. Hence
$(Da)^r-D^r$ lies in the prime ideal of the ring of integers of $K$
above $\ell$ determined by $\iota_\ell$. In particular, $\ell\mid A_r$.
Writing $m_r=\#\{\ell\in\Ll':\ord_\ell(a)=r\}$, we obtain
$2^{m_r}\le A_r\le C^r$, since the product of these distinct primes
divides $A_r$. Consequently
\[
\sum_{\ell\in\Ll'}\ord_\ell(a)^{-e}
=\sum_{r=1}^{\infty}\frac{m_r}{r^e}
\le \frac{\log C}{\log 2}\sum_{r=1}^{\infty}\frac{1}{r^{e-1}}
<\infty
\]
for every $e>2$.
\end{proof}

\begin{coro} \stmtlabel{coro:basic-estimate} There exists a cofinite subset $L$ of $\Ll'$, an integer $v\in \Nn^*$, a finite $\Gal(\Qq)$-stable subset $W$ of $\Ww_q(vw)$ 
such that for every $\ell\in L$ and all $e\in\Nn^*$, the estimate
$\mu_{\Pi^e}(E_\ell^e)\le n^e \sum_{a\in W}\ord_\ell(a)^{-e}$ is true.  
\end{coro}

\begin{proof} Recall that $\orho_\ell: \Pi\to \oG_\ell$ is an epimorphism, $E_\ell=\orho_\ell^{-1}(\oE_\ell)$ and $\oG_\ell$ is a finite discrete group. Hence
\begin{align}\label{eq:mudisc}
\mu_\Pi(E_\ell)=\mu_{\oG_\ell}(\oE_\ell)=\frac{\# \oE_\ell}{\# \oG_\ell}.
\end{align}

By \Cref{thm:central1}, there exists a subset $L$ of $\Ll'$, cofinite in $\Ll'$,  an integer $v\in\Nn^*$, a finite $\Gal(\Qq)$-stable subset $W$ of $\Ww_q(vw)$ and an element $z_L=(z_\ell)_{\ell\in L}$ in the center of 
$G_L$ such that $z_L$ is $W$-controlled. For $\ell\in L$, let $\ol{z}_\ell$ be the image of $z_\ell$ in $\GL_{T_\ell}(\Ff_\ell)$ under the restriction map 
$\GL_{T_\ell}(\Zz_\ell)\to \GL_{T_\ell}(\Ff_\ell)$. 
Then $\ol{z}_\ell\in Z(\oG_\ell)$ since $G_L\to\oG_\ell$ is surjective. 
Hence there exist for every $\ell\in L$
elements $a_{1, \ell}, \cdots, a_{n, \ell}\in W$ such that 
$$\det(T\Id_{\oT_\ell}-\ol{z}_\ell|\oT_\ell)=\prod_{j=1}^n (T-\res_\ell(a_{j,\ell}))$$
in $\kappa_\ell[T]$. 
From \Cref{lemm:jj}, we conclude that 
\begin{align}\label{eq:jj2}
\mu_\Pi(E_\ell)\buildrel \text{\eqref{eq:mudisc}} \over = \frac{\# \oE_\ell}{\# \oG_\ell}\le \sum_{j=1}^n \ord_\ell(a_{j, \ell})^{-1}. 
\end{align}
Since $\mu_{\Pi^e}$ agrees with the completion of the product measure $\mu_\Pi^{\otimes e}$ by \cite[18.4]{FJ}, \Cref{eq:jj2} and Jensen's inequality give
\begin{align*}
\mu_{\Pi^e}(E_\ell^e)
&=\mu_\Pi(E_\ell)^e
\le \left(\sum_{j=1}^n \ord_\ell(a_{j,\ell})^{-1}\right)^e\\
&\le n^{e-1}\sum_{j=1}^n \ord_\ell(a_{j,\ell})^{-e}
\le n^e\sum_{a\in W}\ord_\ell(a)^{-e}.
\end{align*}
The last inequality holds because each $a\in W$ occurs at most $n$ times among $a_{1,\ell},\ldots,a_{n,\ell}$.
\end{proof}

\begin{prop} \stmtlabel{prop:gjpreresult} Let $e\in \Nn^*$. Let $E(e)\mathrel{:=}\bigcap_{n\in\Nn^*}\bigcup_{\ell\in\Ll', \ell\ge n} E_\ell^e$. 
If $e\ge 3$, then  $\mu_{\Pi^e}(E(e))=0$.
\end{prop}

\begin{proof} Let $v, L$ and $W$ be as in \Cref{coro:basic-estimate}. Then $W\subset \Ww_q(vw)$ and $vw\neq 0$. Moreover, by \Cref{coro:basic-estimate}, we have
$$\sum_{\ell\in L} \mu_{\Pi^e}(E_\ell^e)\le\sum_{\ell\in L} n^e \sum_{a\in W}\ord_\ell(a)^{-e} =n^e \sum_{a\in W}\sum_{\ell\in L}\ord_\ell(a)^{-e} $$

Assume $e\ge 3$. Then by \Cref{lemm:weilredsum}, we have $\sum_{\ell\in L}\ord_\ell(a)^{-e} <\infty$ for all $a\in W$ and thus $\sum_{\ell\in L} \mu_{\Pi^e}(E_\ell^e)<\infty$ and - as $\Ll'\setminus L$ is finite -
also $\sum_{\ell\in \Ll'} \mu_{\Pi^e}(E_\ell^e)<\infty$. Borel-Cantelli implies the assertion. 
\end{proof}

\section{On the conjecture of Geyer and Jarden}
Let $K$ be a finitely generated field of characteristic $p>0$, let $A/K$ be an Abelian variety and let $e\in\Nn^*$.
Let $k$ be the exact constant field of $K$. There exists a smooth geometrically connected $k$-variety $X$ with function field $K$
(see \cite[Lemma 2.5]{2026-Baril_Boudreau_Petersen}). After replacing $X$ by a non-empty open subscheme, we may assume that $A$ extends to an abelian scheme over $X$, again denoted by $A$ (see \cite[Remark 20.9]{milne-abvar}). 
Let $\oxi:\Spec(\ol{K})\to X$ be a generic geometric point of $X$ afforded by $\ol{K}$. We have a natural epimorphism $\pi:\Gal(K)\to\Pi:= \pi_1(X, \oxi)$.
For every $\ell\in\Ll'$,
let $T_\ell=\plim_{m\in\Nn^*} A[\ell^m](K^\sep)$ and $V_\ell=T_\ell\otimes_{\Zz_\ell} \Qq_\ell$ and $\rho_\ell: \Pi\to \GL_{T_\ell}(\Zz_\ell)$ the representation of
$\Pi$ on $T_\ell$. Then $(\rho_\ell)_{\ell\in \Ll'}$ is a semisimple (see \cite{zar-finchar75} \cite{moret-bailly_1985}) compatible system pure of weight
$-1$ (see \cite[§19]{milne-abvar}).
Let $\orho_\ell: \Pi\to \GL_{T_\ell}(\Ff_\ell)$ be the corresponding mod-$\ell$ representation. Then $\orho_\ell\circ \pi$ is the action of $\Gal(K)$ on
$A[\ell](K^\sep)$ for $\ell\in \Ll'$.

\begin{lemm} \stmtlabel{lemm:gjresult1} For $\ell\in\Ll$, let  $\hat{E}_\ell(A, e)$ be the set of all $\sigma\in \Gal(K)^e$ such that $A(\ol{K}(\sigma))[\ell]\neq 0$. Let $\hat{E}(A, e)=\bigcap_{n\in\Nn^*}\bigcup_{\ell\in\Ll, \ell\ge n} \hat{E}_\ell(A,e)$. 
If $e\ge 3$, then $$\mu_{\Gal(K)^e}(\hat{E}(A,e))=0.$$ 
\end{lemm}

\begin{proof} The assertion is immediate if $\dim(A)=0$, so we may assume that $\dim(A)>0$.
For $\ell\in \Ll'$, the group scheme $A[\ell]$ is finite \'etale over $K$ and $\ol{K}(\sigma)/K^\sep(\sigma)$ is purely inseparable. It follows that 
$A(\ol{K}(\sigma))[\ell]=A(K^\sep(\sigma))[\ell]$ for all $\ell\in \Ll'$ and all $\sigma\in \Gal(K)^e$ and thus
\begin{align}
\hat{E}_\ell(A, e)=\{\sigma\in \Gal(K)^e: A(K^\sep(\sigma))[\ell]\neq 0\}. 
\end{align}
Let $E_\ell\subset \Pi$ be as in \Cref{setup:complete} but for this particular compatible system and $E(e)=\bigcap_{n\in\Nn^*}\bigcup_{\ell\in\Ll', \ell\ge n} E_\ell^e$.

If $\sigma=(\sigma_1,\ldots,\sigma_e)\in\hat{E}_\ell(A,e)$ for
$\ell\in\Ll'$, then every $\sigma_i$ fixes the same nonzero point of
$A[\ell](K^\sep)$. Hence $\pi(\sigma_i)\in E_\ell$ for every $i$.
Taking upper limits gives $\hat{E}(A,e)\subseteq(\pi^e)^{-1}(E(e))$.
We obtain
$\mu_{\Gal(K)^e}(\hat{E}(A,e))\le\mu_{\Pi^e}(E(e))$.
Hence \Cref{prop:gjpreresult} implies the assertion.\end{proof}

\begin{lemm} \stmtlabel{lemm:gjresult3} Consider the situation of \Cref{lemm:gjresult1}. 
 Let $\hat{E}'(A, e)$ be the set of all $\sigma\in \Gal(K)^e$ such
 that $\#A(\ol{K}(\sigma))_\tor=\infty$. 
If $e\ge 3$, then $\mu_{\Gal(K)^e}(\hat{E}'(A,e))=0$. 
\end{lemm}

\begin{proof} Let $E''(A,e)$ be the set of all $\sigma\in \Gal(K)^e$ such that there exists an $\ell\in\Ll$ with $\# A(\ol{K}(\sigma))[\ell^\infty]=\infty$. Then 
$\hat{E}'(A,e)\subset \hat{E}(A,e)\cup E''(A,e)$. We have $\mu_{\Gal(K)^e}(E''(A, e))=0$ by \cite{JJ}. Hence the assertion follows, taking into account \Cref{lemm:gjresult1}. 
\end{proof}

\begin{thm} \stmtlabel{gj-main-thm} Let $K$ be a finitely generated field of characteristic $p>0$.  Let $e\in \Nn^*$ be an integer with $e\ge 3$. Let $X(e)$ be the set of all $\sigma\in \Gal(K)^e$ 
such that for every Abelian variety $B/\ol{K}(\sigma)$, the group $B(\ol{K}(\sigma))_\tor$ is finite. 
Then $\mu_{\Gal(K)^e}(X(e))=1$. 
\end{thm}

\begin{proof} We use the countability argument of \cite[Lemma 3.5]{JJ}. The set $\FFF$ of all intermediate fields $F$ of $\ol{K}/K$ that are finite over $K$ is countable. For every $F\in \FFF$, the set $\AAA(F)$ of all isomorphism classes of 
Abelian varieties over $F$ is countable. For $F\in \FFF$ and $A\in \AAA(F)$, let $Y(F,A,e)$ be the set of all $\sigma\in \Gal(F)^e$ such that 
$A(\ol{F}(\sigma))_\tor$ is infinite, where we take $\ol{F}=\ol{K}$. Every Abelian variety over $\ol{K}(\sigma)$ descends to a finite extension $F$ of $K$ contained in $\ol{K}(\sigma)$. For such $F$, we have $\sigma\in\Gal(F)^e$ and $\ol{F}(\sigma)=\ol{K}(\sigma)$. Thus $\Gal(K)^e\setminus X(e)=\bigcup_{F\in \FFF}\bigcup_{A\in \AAA(F)} Y(F,A,e)$. By \Cref{lemm:gjresult3}, we have $\mu_{\Gal(F)^e}( Y(F,A,e))=0$ for every $F\in \FFF$ and every $A\in \AAA(F)$. Hence 
$\mu_{\Gal(K)^e}( Y(F,A,e))=0$ for every $F\in \FFF$ and every $A\in \AAA(F)$. As countable unions of zero sets are zero sets, we conclude  
$\mu_{\Gal(K)^e}(\Gal(K)^e\setminus X(e))=0$. The assertion follows. 
\end{proof}

\subsection*{Statement on the use of AI}
The idea for this paper dates back to 2025. The mathematical content and writing of the paper was produced by the authors, and 
they undertook several rounds of manual proofreading. They also used AI for
proofreading and for routine editorial tasks, including preparing bibliographic
entries, adjusting \LaTeX{} packages, and standardizing capitalization.
S.P. thanks GPT-6.2 Astra for its valuable editorial feedback and for lively
and helpful discussions of the mathematics around this project. The authors take full responsibility for the mathematical content of this paper.

\input{gj-bib}
\end{document}

%% file: math.tex
\newtheorem{leer}{}[section]
\newtheorem{thm}[leer]{Theorem}
\newtheorem{conj}[leer]{Conjecture}
\newtheorem{rema}[leer]{Remark} 
\newtheorem{prop}[leer]{Proposition}
\newtheorem{lemm}[leer]{Lemma}

\newtheorem{coro}[leer]{Corollary}

\newtheorem{fact}[leer]{Fact}
\newtheorem{setup}[leer]{Setup}

\newtheorem{intthm}{Theorem}

\newtheorem{intcoro}[intthm]{Corollary}

\newtheorem{intdefi}[intthm]{Definition}

\newcommand{\Spec}{\mathrm{Spec}}
\newcommand{\ol}[1]{\overline{#1}}

\newcommand{\plim}{\mathop{\varprojlim}\limits}

\newcommand{\AAA}{\mathscr{A}}

\newcommand{\FFF}{\mathscr{F}}
\newcommand{\GGG}{\mathscr{G}}

\newcommand{\KKK}{\mathscr{K}}

\newcommand{\VVV}{\mathscr{V}}

\newcommand{\ZZZ}{\mathscr{Z}}

\newcommand{\Cc}{{\mathbb{C}}}

\newcommand{\Ff}{{\mathbb{F}}}
\newcommand{\Gg}{{\mathbb{G}}}

\newcommand{\Ll}{{\mathbb{L}}}

\newcommand{\Nn}{{\mathbb{N}}}

\newcommand{\Qq}{{\mathbb{Q}}}
\newcommand{\Rr}{{\mathbb{R}}}

\newcommand{\Ww}{{\mathbb{W}}}

\newcommand{\Zz}{{\mathbb{Z}}}

\newcommand{\og}{{\ol{g}}}

\newcommand{\ox}{{\ol{x}}}

\newcommand{\oz}{{\ol{z}}}

\newcommand{\oE}{{\ol{E}}}

\newcommand{\oG}{{\ol{G}}}

\newcommand{\oK}{{\ol{K}}}

\newcommand{\oT}{{\ol{T}}}

\newcommand{\GL}{\mathrm{GL}}

\newcommand{\Gal}{\mathrm{Gal}}

\newcommand{\ord}{{\mathrm{ord}}}